\documentclass[11pt]{article}
\usepackage[T1]{fontenc}
\usepackage{amsmath,amssymb,amsthm,geometry,hyperref}
\newtheorem{theorem}{Theorem}[section]
\newtheorem{corollary}[theorem]{Corollary}
\newtheorem{example}[theorem]{Example}
\newcommand{\HH}{\operatorname{Hilb}}
\newcommand{\Ass}{\operatorname{Ass}}
\newcommand{\Supp}{\operatorname{Supp}}
\newcommand{\Ind}{\operatorname{Ind}}
\newcommand{\m}{\mathfrak m}
\newcommand{\p}{\mathfrak p}
\newcommand{\K}{\mathbb K}
\newcommand{\ar}{\operatorname{adeg}}
\title{Discrepancy Modules of Powers of Edge Ideals: Structure and Local Multiplicities}
\author{Luis Alfredo Dupont Garc\'ia\\ \small Facultad de Matem\'aticas, Universidad Veracruzana}
\date{}
\begin{document}
\maketitle
\begin{abstract}
We study the three discrepancy modules arising from ordinary powers, their integral closures and symbolic powers of an edge ideal. At level $q$, induced odd cycles of length $2q-1$ give simultaneous finely graded summands of the two quotients with symbolic numerator. For the integral-closure quotient by the ordinary power, the witnesses are separated pairs of induced odd cycles of total length $2q$. The complementary module has precisely the support of the preceding discrepancy module. At the first nonzero exponent this yields a complete decomposition, a Betti polynomial and a Cohen--Macaulay criterion. We characterize graphs for which all nonzero symbolic-ordinary discrepancy modules are Cohen--Macaulay and prove the same criterion for symbolic-integral discrepancy. We compute local torsion lengths by convolution and give a finite formula for the degree and leading coefficient of the eventual local polynomial for the integral-ordinary discrepancy. Simultaneous edge multiplication embeds each module into copies of the next remainder, yielding persistence of associated primes.
\end{abstract}

\section{Questions and relationship to earlier work}
Let $G$ be a finite simple graph, $S=\K[x_v:v\in V(G)]$ over a field, and $I=(x_ux_v:uv\in E(G))$. Write
\[
 O_q=I^q,\quad B_q=\overline{I^q},\quad T_q=I^{(q)},\qquad
 D_q=T_q/O_q,\quad E_q=T_q/B_q,\quad C_q=B_q/O_q.
\]
Throughout, $M$ denotes any one of $D,E,C$, with the same choice on all induced subgraphs. Set $M_q=0$ for $q\le0$. For $W\subseteq V(G)$ write $\p_W=(x_v:v\notin W)$.

For an induced odd cycle, a monomial class can have a particularly simple annihilator even when the entire discrepancy module is complicated. Do the cyclic submodules arising from witnesses of exact length split off simultaneously? What happens to the support after all the summands appearing at a given exponent are removed? Theorem~\ref{split} answers both questions. The support of the complement admits an exact description even though the complement need not be the preceding module.

A second question concerns the lengths at associated primes, including embedded primes. Corollary~\ref{jump} counts the first local contributions using maximal independent sets. Theorem~\ref{length} expresses these lengths at a fixed coordinate prime through the torsion of residual graphs. We then separate the contributions of distinct dimensions to arithmetic degree. Theorem~\ref{persist} locates edge multiplication inside the remainder. Theorems~\ref{components} and~\ref{betti} describe the other finely graded summands and give finite homological tests. Theorem~\ref{asymptotic} compares the leading orders of the three local lengths.

Our uniform criterion (Theorem~\ref{depth}) concerns both $D$ and $E$. After removing the bipartite components, every induced odd cycle must dominate the remaining graph. The removed components must be isolated vertices or single edges. These two conditions are also sufficient. The proof gives a depth formula under a finite-level domination hypothesis. Theorems~\ref{graph} and~\ref{oneedge} study generation and injectivity separately. For $C$, Theorem~\ref{cells} computes the exact eventual degree and leading coefficient by a finite decomposition. Example~\ref{cycles} gives a closed formula on two odd cycles. Theorem~\ref{stable} gives effective stabilization thresholds. Finally we give a filtration valid even when there are no cycles of the required exact length. An example shows why its layers cannot in general be treated as summands.

\paragraph{Scope of the revision and relation to earlier work.}
Version 1 of this work \cite{solo} was titled \emph{A proof of Minh's conjecture: the regularity of symbolic powers of edge ideals}. Its Theorem 1.1 and the equality in Corollary 1.2 also appear in Theorems 1.2 and 12.1 of the joint preprint with J. Mart\'inez-Bernal \cite{joint}. The two treatments share lower-bound witnesses and portions of the upper-bound arguments. The present paper omits those regularity proofs and develops the study of witness annihilators and dimensions begun in Section 6 of version 1. The splitting, remainder and length statements below concern that revised question. The residual rule in Section 2.3 of version 1 also appears in \cite[Lemma 7.1]{joint}. For the equality of all three regularities see also the earlier Theorem~1.1 of Chen and Hu \cite{CH}. This revision supersedes version 1 as the account of the module structure. For the regularity arguments shared with version 1 we refer readers to \cite{joint}. The results on splitting and local lengths are developed here beyond the conclusions of version 1. We make no priority claim concerning that conjecture.

In joint work with Mart\'inez-Bernal \cite[Theorem 5.2(b)]{inter}, we computed a multigraded decomposition of $C_q$ for the two-triangle family $E_d$. At $q=3$ its unique term is exactly the pair summand below. For $q>3$ that calculation resolves the remainder in greater detail for this family. Our questions here concern simultaneous splitting for arbitrary graphs, the exact support of the complement, the convolution for local lengths, the uniform Cohen--Macaulay criterion and the cell formula for $C$. The support and associated-prime descriptions for $D$ recalled below, ordinary persistence \cite{MMV}, and the volume interpretation in Section~7 serve as background.

The finite minimal-generator data for $D_q$ are the symbolic defect antichains of Rasheed and Yao \cite[Definition 2.4, Proposition 2.8 and Algorithm 1]{RY}. Their transfer formulas under graph blow-ups count and grade these generators. We use those data as background for the module-theoretic distinctions studied here: the action of variables, the splitting of components, local torsion lengths and the images of edge multiplication between consecutive levels. Our Hilbert series of the entire modules and the series of local lengths are different from the generator series in \cite[Theorem 3.1]{RY}. We do not claim the minimal-generator test for $D_q$ or its finite search box as new. See also Cooper, Da Silva, Gutkin and Reimer \cite{CDGR} for Eliahou--Kervaire splittings of symbolic powers of complete graphs and their study of parallelizations. Those ideal splittings are distinct from direct sums of discrepancy modules.

For the symbolic-ordinary comparison see also Chau, Roy and Saha \cite{CRS}. Kumar, Minh and Vu \cite[Theorems 2.1(2) and 3.1]{KMV} identify the associated primes of $D_q$ with the embedded primes of $S/I^q$ and compare their local $v$-numbers. Their proof of Theorem 4.2 uses the triangle colon underlying the first-level case at $q=2$. See also \cite{MP} for symbolic defects. For relative complexes see \cite{HM}. The support and dimension of $D_q$ are described in \cite[Theorem 4.9 and Corollary 4.10]{Muta}; see also \cite[Corollary 4.1]{KMV} for dimension. We include the support argument to identify the complement in the splitting. We use the standard Newton polyhedron description of integral closure \cite{HS}. In particular, numerator and denominator tests can be made using the maximum size of an integral matching for $O_q$, the maximum fractional matching mass for $B_q$, and the minimum cover weight for $T_q$, with vertex capacities or weights given by the exponent vector. Membership means that the relevant quantity is at least $q$.

\begin{center}
\begin{tabular}{ll}
\hline
Notation & Meaning \\
\hline
$\mathcal A_q,\mathcal B_q$ & Witnesses at level $q$ and through level $q$ \\
$L_A,J_A,R_A$ & Exterior graph, annihilator and quotient ring \\
$\mathcal R_q$ & Complement to the exact-level summands \\
$h_H(p)$ & Length of maximal-ideal torsion on $H$ \\
$\lambda_W(q)$ & Local torsion length at the coordinate prime \\
$\mathsf D$ & Vertex-edge incidence matrix in Section~10 \\
\hline
\end{tabular}
\end{center}
\section{The summands contributed by cycles of exact length}
Write $N(A)$ for the vertices outside $A$ adjacent to it and $\Ind(G)$ for the family of independent sets. For a vertex set $A$ write $N[A]$ for its closed neighbourhood, $L_A=G-N[A]$, $x_A=\prod_{v\in A}x_v$ and
\[
 J_A=(x_v:v\in N[A])+I(L_A)S,\qquad R_A=S/J_A.
\]
Thus $R_A$ is the independence ring of $L_A$, viewed over $S$. The empty exterior gives $\K$. A pair of cycles below is unordered, vertex-disjoint and has no edge joining its members.

For $D,E$ let $\mathcal A_q$ consist of vertex sets inducing an odd cycle of length exactly $2q-1$. For $C$ take vertex sets inducing a pair of odd cycles of total length exactly $2q$. Put $\mathcal B_q=\bigcup_{p=1}^q\mathcal A_p$, with $\mathcal B_0=\varnothing$. We suppress the dependence on $M$.
\paragraph{Witness criterion and annihilators.}
On a single odd cycle the first symbolic defect generator is classical; see also \cite[Section 5.4]{RY}. The following argument is used to identify the annihilator with the exterior ring and to handle the subsequent splitting. We give details for the criterion $M_q(G)\ne0\iff\mathcal B_q(G)\ne\varnothing$ of \cite[Theorem 1.2]{joint} and the witness calculation of \cite[Lemma 5.2 and Proposition 6.1]{solo}.

We use the following conventions throughout. A matching may use an edge repeatedly subject to vertex capacities. Its fractional analogue permits nonnegative real edge weights. An integral order for the fractional test means the floor of its optimum. In particular, all three tests at a fixed positive threshold $q$ are invariant under truncation of any coordinate at $q$. A matching can be reduced to total mass exactly $q$ whenever the threshold is met, and a cover using a truncated coordinate already has cost at least $q$.

For $D,E$, restrict a surviving exponent vector to its positive support. This preserves both matching optima since zero capacities cannot carry edges, and preserves cover cost since all omitted vertices can be added for free. A bipartite support would give equality of integral matching and minimum cover weight by capacitated K\H{o}nig duality. A shortest odd cycle is induced, and a cycle of length $2p-1$ supplies $p-1$ disjoint edges. Thus $p-1<q$.

For $C$, take an extreme fractional matching of mass at least $q$ maximizing mass under the integral capacities. Subtract the integer parts of its edge weights. Each component of the remaining positive edges is an odd cycle of half-edges (edges of weight $1/2$). Indeed the fractional columns restricted to tight vertex rows must be independent, as follows. Otherwise a nonzero perturbation supported on the fractional edges preserves tight rows, while a sufficiently small step in either direction respects slack rows and nonnegativity, contradicting extremality. Here tightness is measured in the original capacity constraints, with all integral parts held fixed. A tight vertex incident to a fractional edge has at least two such edges by integrality. In each component the number of fractional edges is at most the number of tight vertices, so degree counting forces equality, all vertices tight and all degrees two. Alternating perturbations exclude even cycles, and consecutive fractional parts sum to one.

Write $k$ for the number of cycles and $l$ for the sum of the integer parts plus the sum of the matching numbers of these cycles. Then $l<q\le l+k/2$. Any two cycles joined by an edge allow a gain of one over $l$ by leaving its endpoints unmatched on the cycles and using that edge. If every pair were joined, pairing cycles arbitrarily would give $l+\lfloor k/2\rfloor\ge q$. Thus some two are separated. Their total length is at most $2l+2\le2q$, and shortening each to a shortest odd cycle on its vertices yields the required induced pair.

Conversely, for $A\in\mathcal A_p$, $p\le q$, fix an edge $uv$ of the first cycle and let
\[
 z=x_A(x_ux_v)^{q-p}
 .
\]
For a single cycle every cover costs at least $p+(q-p)$, whereas the total mass $2q-1$ precludes a fractional matching of size $q$. For a pair, half-weight both cycles and add $q-p$ copies of $uv$. This attains fractional size $q$, but odd mass on each separated component forces integral size at most $q-1$. Thus $z$ survives.

In either case we can match $q-1$ edges leaving any prescribed cycle vertex exposed, by matching the remaining even path, leaving one exposed vertex also on the other cycle if present, and then adding the padding edges. An extra neighbour of a cycle vertex therefore kills the class, as does any exterior edge. Conversely, multiplying by variables supported on an independent subset of $L_A$ adds only isolated positive vertices and cannot improve the denominator matching. This proves $\operatorname{Ann}_S(z)=J_A$.

\paragraph{A capacity calculation for coordinate inversion.}
For independent $W$, write $U=N(W)$ and $H=G-N[W]$. Fix exponents $b,a$ on $U,V(H)$ respectively. Inverting $x_W$ permits raising every exponent on $W$ to at least $q$. At threshold $q$ a minimum cover test may ignore covers meeting $W$, since they already cost at least $q$. The remaining covers contain $U$ and restrict to covers of $H$. For either matching test at most $|b|$ units can meet $U$, and every other used edge lies in $H$. Conversely allocate $\min(q,|b|)$ units from $U$ to chosen neighbours in $W$, using integral amounts. Even if all choices coincide the available capacity suffices. A residual matching supplies any deficit. Thus each test at level $q$ reduces to its counterpart at level $q-|b|$ on $H$, with nonpositive thresholds automatic. This proves the rule used below directly, cf.\ \cite[Lemma 7.1]{joint}.

\begin{theorem}\label{split}
For every $q\ge1$ there is a canonical decomposition in the fine grading
\[
 M_q(G)=
 \bigoplus_{A\in\mathcal A_q} R_A(-\mathbf 1_A)
 \ \oplus\ \mathcal R_q,\qquad
 \Supp_S \mathcal R_q=\Supp_S M_{q-1}(G).
\]
The inclusion of the $A$-summand sends its generator to the class of $x_A$. Moreover
\[
 \sqrt{\operatorname{Ann}_S \mathcal R_q}=\bigcap_{A\in\mathcal B_{q-1}}J_A,\qquad
 \sqrt{\operatorname{Ann}_S M_q}=\bigcap_{A\in\mathcal B_q}J_A .
\]
An empty intersection denotes $S$.
\end{theorem}
\begin{proof}
By the preceding annihilator calculation the surviving monomials of the $A$-summand are exactly $x_A m$ with $m$ supported on an independent set of $L_A$. In the graph on the support of such a monomial, the nonisolated vertices form precisely $A$. Hence distinct summands have disjoint monomial bases.

Take the span $\mathcal R_q$ of the remaining nonzero monomial classes. If multiplication could carry one of them into the displayed sum, a divisor of some $x_A m$ outside the sum would belong to the numerator. Any divisor containing $x_A$ already belongs to the sum. If it misses a vertex of $A$, the exterior vertices remain isolated in the support. For a cycle of length $2q-1$, deleting a vertex leaves a path on $2q-2$ vertices with a cover of size $q-1$. Adding zero-weight vertices to this cover costs nothing, so the divisor fails the symbolic test. For a pair of total length $2q$, the mass on the nonisolated vertices is at most $2q-1$, insufficient for a fractional matching of size $q$. This proves that $\mathcal R_q$ is a submodule. This also proves uniqueness of the fine complement. Every nonzero homogeneous component in the fine grading is a line, so a graded complement must contain the entire line in every degree missing from the specified summands and zero in every other degree. We make no uniqueness claim for complements in the total grading.

We prove the radical assertions by testing squarefree monomials $x_W$. The radical of the annihilator of a finite monomial module contains $x_W$ exactly when localization at $x_W$ is zero. Only independent $W$ can survive. Suppose a monomial class survives inversion of $W$. Choose a nonzero monomial class before localization that survives every multiplication by $x_W$. Such a representative exists by the monomial grading. The capacity calculation above gives a nonzero class on $H=G-N[W]$ at level $p=q-t$, where $t$ is the degree on $N(W)$ and $p>0$. Restrict further to the positive support in $H$. Membership is unchanged since vertices of weight zero may be included in covers for free and carry no matching capacity. The existence criterion supplies a witness $A\in\mathcal B_p$ inside this support. Thus $x_W\notin J_A$.

For $\mathcal R_q$ this argument must produce a witness in $\mathcal B_{q-1}$. If $t>0$, then $p<q$ already. For $t=0$ any earlier witness suffices. If instead the witness has exact level $q$, then $t=0$ and the representative after multiplication is divisible by $x_A$. Its nonzero class lies in the $A$-summand, contradicting stability of $\mathcal R_q$. Conversely every earlier witness gives the padded class above. Its nonisolated support is precisely that earlier witness, so it belongs to $\mathcal R_q$ and survives inversion whenever $x_W\notin J_A$. For $M_q$ the same reasoning includes exact-level witnesses. All the $J_A$ are radical, proving both identities and the support equality.
\end{proof}

\paragraph{Dimension and stabilization from version 1.}
Theorem~\ref{split} recovers \cite[Corollary 6.2]{solo} for $E,C$ and gives the corresponding statement for $D$ (see also \cite[Corollary 4.10]{Muta}). With $\dim 0=\max\varnothing=-\infty$, set
\[
 d_q=\max_{A\in\mathcal B_q}\alpha(L_A).
\]
Then $\dim M_q=d_q$ and $\dim\mathcal R_q=d_{q-1}$. Indeed, the dimension of a finite union of closed sets is the maximum of their dimensions, and $\dim S/J_A=\alpha(L_A)$ by the independent-set description. Hence once witnesses occur, the first level at which the dimension reaches its eventual value is the smallest level of a witness maximizing $\alpha(L_A)$ over all witnesses. At each strict increase all components of maximal dimension are accounted for by exact-level summands. In particular, at such a level
\[
 e(M_q)=\sum_{A\in\mathcal A_q,\ \alpha(L_A)=d_q}
 \#\{F\in\Ind(L_A): |F|=d_q\}.
\]
Indeed the remainder has smaller dimension, shifts preserve multiplicity, and each top-dimensional coordinate component of the reduced exterior ring contributes one by the associativity formula. This includes the empty exterior, with one empty face.

\begin{corollary}\label{first}
At the first exponent $q$ for which $M_q\ne0$ the remainder is zero. Write $S_A'=\K[x_v:v\in V(L_A)]$, $n_A=|N[A]|$, and let $P_N^R(u,t)=\sum_{i,j}\beta^R_{i,j}(N)u^it^j$. At this exponent
\[
 P_{M_q}^{S}(u,t)=\sum_{A\in\mathcal A_q}t^{|A|}(1+ut)^{n_A}P_{R_A}^{S_A'}(u,t),
 \qquad
 \operatorname{depth}_S M_q=\min_A\operatorname{depth}_{S_A'}R_A .
\]
The module is Cohen--Macaulay precisely when all exterior rings are Cohen--Macaulay of the same dimension. At every exponent the displayed polynomial on the right is a coefficientwise lower bound.
\end{corollary}
\begin{proof}
A finite module of empty support is zero. For each summand tensor a minimal resolution over $S_A'$ with the Koszul resolution on the $n_A$ complementary variables. The variables are disjoint, so the resulting resolution is exact and minimal. Depth of a direct sum is the minimum, while dimension is the maximum. Killing the complementary variables does not change the depth of an exterior ring. The bound follows by additivity of Betti numbers.
\end{proof}

\begin{example}
For two disjoint triangles at $q=3$, $C_3$ is a single copy of $\K(-6)$, in total degree notation. For $D_3$ there is no induced five-cycle, so the entire module is the remainder. In contrast, for the disjoint union of a triangle and a five-cycle at $q=3$, $D_3$ contains a shifted copy of the triangle's independence ring as a direct summand and the earlier triangle guarantees a nonzero remainder.
\end{example}

\begin{corollary}\label{generic}
For all $q$, $D_q\to E_q$ is an isomorphism at every minimal prime of the common support. When $C_q\ne0$,
\[
 \dim C_q\le \dim E_q-1.
\]
In particular $D_q$ and $E_q$ have the same multiplicity whenever they are nonzero.
\end{corollary}
\begin{proof}
By Theorem~\ref{split}, the independent sets indexing surviving localizations for $D,E$ are the same. If $W$ survives for $C$, it lies outside the closed neighbourhood of an admissible pair. Adjoining one vertex of the second cycle gives a strictly larger independent set outside the closed neighbourhood of the first. Hence $\p_W$ cannot be minimal for $E$ and the dimension drops by at least one. Localize $0\to C_q\to D_q\to E_q\to0$ and apply the associativity formula for multiplicities.
\end{proof}

\section{Local lengths at all coordinate primes}
For $W\subseteq V(G)$ define
\[
 \lambda_W(q)=\ell_{S_{\p_W}} H^0_{\p_WS_{\p_W}}\big((M_q(G))_{\p_W}\big),
 \qquad h_H(p)=\dim_\K H^0_{\m_H}(M_p(H)).
\]
Here $\m_H$ is the homogeneous maximal ideal of the polynomial ring on $H$. Set $c_r(t)=[z^t](1-z)^{-r}$, so $c_0(t)$ is one at zero and zero otherwise.

\begin{theorem}\label{length}
If $W$ contains an edge, $\lambda_W(q)=0$. Otherwise set $U=N_G(W)$, $r=|U|$ and $H=G-N_G[W]$. Then
\[
 \lambda_W(q)=\sum_{p=1}^q c_r(q-p)h_H(p),\qquad
 \sum_{q\ge1}\lambda_W(q)z^q=
 \frac{\sum_{p\ge1}h_H(p)z^p}{(1-z)^r}.
\]
More precisely, over $F=\K(x_w:w\in W)$, the local torsion has an $F$-vector space decomposition indexed by $b\in\mathbb N^U$, $|b|<q$, with summand
$x^b F\otimes_\K H^0_{\m_H}(M_{q-|b|}(H))$.
\end{theorem}
\begin{proof}
Inverting both endpoints of an edge makes all three ideals the unit ideal. For independent $W$, first extend to $R=F[x_U,x_{V(H)}]$. The local ring at $\p_W$ is $R_{(x_U,x_{V(H)})}$.

In each fine degree $(b,a)$ the capacity calculation in Section~2 gives the same test for all representatives after the $W$-variables become units. Passing from Laurent coefficients to their fraction field $F$ preserves precisely these degrees: a monomial ideal is a direct sum of full coefficient spaces in the allowed degrees. Further localization at the displayed maximal ideal cannot add a monomial to any of the three ideals, since a multiplier outside that ideal has nonzero constant term. Thus the slice at $b$ is the scalar extension of $M_{q-|b|}(H)$ as a module in the $H$-variables, with the usual monomial action. It vanishes for $|b|\ge q$.

It follows that the extended module, viewed over $F[x_{V(H)}]$, is the direct sum of the residual slices. The slice decomposition is taken before localizing at the maximal ideal of $R$. The action of $x_u$ for $u\in U$ generally moves between slices. The ideal $(x_U)^q$ kills the entire module. Thus torsion for $(x_U,x_{V(H)})$ equals torsion for $(x_{V(H)})$ by the binomial expansion of a power of the sum. This last operation respects the slices and extension of the field. Localizing at the maximal ideal preserves the finite-length torsion and creates no additional torsion, since degree-zero local cohomology commutes with localization. Each simple factor has $F$-dimension one. Counting $b$ gives the result.
\end{proof}

\begin{corollary}\label{count}
Write $M_p(H)=J^+_p/J^-_p$. Then $h_H(p)$ counts precisely the vectors
$a\in\{0,\ldots,p-1\}^{V(H)}$ satisfying
\[
 x^a\in J^+_p\setminus J^-_p,\qquad
 x^a x_v^p\in J^-_p\quad(v\in V(H)).
\]
In particular all the local lengths are independent of the field.
\end{corollary}
\begin{proof}
A nonzero monomial class is torsion exactly when some power of each variable kills it. In an ordinary product of $p$ edges the incidence at a vertex is at most $p$. The same holds for a fractional product of total mass $p$. These are the only two possible denominators. Increasing a coordinate beyond $p$ cannot change either test. Thus a coordinate already at least $p$ precludes torsion and adding $p$ suffices for every test. Monomial classes form a basis and the membership tests are combinatorial.
\end{proof}

\begin{corollary}
Let $W$ be independent, with $r,H$ as in Theorem~\ref{length}. For $r>0$, $\p_W\in\Ass M_q$ if and only if $h_H(p)>0$ for some $p\le q$. Once such a prime occurs it persists. If the first such index is $p_0$, then
\[
 \lambda_W(q)\ge h_H(p_0)\binom{q-p_0+r-1}{r-1}\quad(q\ge p_0).
\]
For $r=0$ the exact test is $h_H(q)>0$.
\end{corollary}
\begin{proof}
For a finite module over a local ring, the maximal ideal is associated precisely when the maximal-ideal torsion is nonzero. Apply Theorem~\ref{length} and positivity of $c_r(t)$ for $r>0$.
\end{proof}

\begin{corollary}[First local occurrence]\label{jump}
Suppose that $(M_q)_{\p_W}\ne0$ and $(M_{q-1})_{\p_W}=0$. Then
\[
 \lambda_W(q)=\#\{A\in\mathcal A_q: W\text{ is a maximal independent set of }L_A\}.
\]
In particular at this first occurrence in the support, $\p_W$ is associated precisely when the set on the right is nonempty.
\end{corollary}
\begin{proof}
Only the displayed summands of Theorem~\ref{split} remain after localization. The ideal $J_A$ is squarefree and its minimal primes are exactly the $\p_F$ for maximal independent sets $F$ of $L_A$. A reduced Noetherian ring has no embedded associated primes. At a minimal prime its localization is a field and contributes length one. At all other primes the degree-zero torsion contributes zero.
\end{proof}

For instance, take the disjoint union of a triangle and a single edge $uv$ at exponent two, with $M=D$. The prime for $W=\varnothing$ belongs to the support but has length zero, whereas $W=\{u\}$ and $W=\{v\}$ each give length one. Thus entering the support and becoming associated are distinct conditions.

\section{Dimension layers and an example}
Let $\ar_j$ denote arithmetic degree summed over associated primes of dimension $j$, each weighted by its local torsion length and its degree.
\begin{theorem}
For $j\ge0$ one has
\[
 \sum_{q\ge1}\ar_j(M_q(G))z^q=
 \sum_{\substack{W\in\Ind(G)\\|W|=j}}
 \frac{\sum_{p\ge1}h_{G-N[W]}(p)z^p}{(1-z)^{|N(W)|}} .
\]
At fixed $q$ the largest $j$ with nonzero coefficient is the dimension of the nonzero module, and that coefficient is its ordinary multiplicity.
\end{theorem}
\begin{proof}
Associated primes are coordinate primes by the fine grading. Each coordinate quotient has degree one and dimension $|W|$. The assertion follows by summation and the associativity formula for multiplicity at the top dimension, where each localization already has finite length.
\end{proof}

\begin{example}
This is the family $G_d$ of \cite[Section 4]{inter}, where the invariant studied was regularity of intermediate ideals. Here we compute multiplicity. Start with the disjoint union of a triangle and a star with centre $v$ and $d\ge1$ leaves $W$. Join $v$ to all three triangle vertices to obtain $G$. For $M=D,E$ one has
\[
 \dim M_q=d,\qquad e(M_q)=\sum_{k=1}^{\lfloor q/2\rfloor}\binom{q-2k+3}3\qquad(q\ge2).
\]
The symbolic and ordinary threshold tests on cliques are given in \cite[Lemma 4.1]{RY}. In the present triangle case the three weighted cover inequalities are $a_i+a_j\ge p$. Under these inequalities ordinary and fractional membership both reduce to $|a|\ge2p$. To see sufficiency, truncate each coordinate at $p$. The truncated total is at least $2p$ by the pair inequalities. Reduce to a triple of sum $2p$ with each entry at most $p$. The multiplicity on each edge can be taken as $p$ minus the opposite entry. A triangle discrepancy class is therefore specified by $b_i=p-a_i>0$, $b_i+b_j\le p$ and $\sum b_i>p$. All classes are torsion since increasing any one coordinate sufficiently yields membership.

Put $k=\sum b_i-p$. The inequalities are equivalent to $b_i\ge k$, so the count is
\[
 h_{K_3}(p)=\sum_{k=1}^{\lfloor p/2\rfloor}\binom{p-2k+2}2.
\]
The only maximal independent set under inclusion among those with nonzero localized discrepancy is $W$. Indeed, inverting the centre leaves an empty residual graph, and inverting a triangle vertex leaves an edgeless graph. Inverting all leaves leaves the triangle with $r=1$. Theorem~\ref{length} therefore gives the asserted sum by the hockey-stick identity. In particular the multiplicities at $q=2,3,4$ are $1,4,11$.
\end{example}
\section{Multiplication into the remainder}
\begin{theorem}\label{persist}
Let $G$ have at least one edge. For each of the three families, simultaneous multiplication by the edges induces an injection
\[
 M_q\longrightarrow \bigoplus_{e\in E(G)} \mathcal R_{q+1}(\mathbf 1_e),
 \qquad z\longmapsto (x_ez)_e.
\]
In particular $\Ass M_q\subseteq\Ass \mathcal R_{q+1}\subseteq\Ass M_{q+1}$, including the homogeneous maximal ideal. Here the shift makes the map homogeneous of degree zero.
\end{theorem}
\begin{proof}
Multiplication by an edge increases the numerator order by at least one and preserves denominator membership at the increased level. The image misses every exact-level summand. Indeed if $x_e m=x_A f$ is a surviving monomial there, both endpoints of $e$ must belong to $A$ since the remaining support is independent and separated from $A$. For a single cycle of length $2q+1$, deleting the endpoints leaves a path on $2q-1$ vertices with a cover of size $q-1$. Thus $m$ fails the symbolic test at $q$. For two cycles of total length $2q+2$, deletion leaves a path and an odd cycle, each with an odd number of vertices. On the path the maximum fractional matching has size at most half its order rounded down by bipartiteness. Even allowing half the order on the cycle gives less than $q$ in total. Thus $m$ fails the integral-closure test.

For $D,C$ injectivity follows from $(I^{q+1}:I)=I^q$ by Mart\'inez-Bernal, Morey and Villarreal \cite[preprint, Lemma 2.12]{MMV}. In particular the kernel for $C$ is $((O_{q+1}:I)\cap B_q)/O_q=0$. For $E$, $(B_{q+1}:I)=B_q$ follows from the Newton polyhedron. Indeed if $a$ is outside $q\operatorname{NP}(I)$, separation gives $w\ge0$ with $w\cdot a<q\min_e w\cdot\mathbf 1_e$. Adding a minimizing edge still violates the inequality at $q+1$. The claims on primes follow from the injection and Theorem~\ref{split}.
\end{proof}

For the Ratliff approach to discrepancy modules see also \cite[Section 7]{HM}. For $D$ the usual persistence of the embedded primes also follows from the description of $D_q$ as the kernel of $S/O_q\to S/T_q$ and \cite{MMV}. The refinement here is the location of the images in the complementary summand. For an edgeless graph all three modules vanish.

\begin{corollary}\label{threshold}
With the notation of Theorem~\ref{length}, for independent $W$ one has
$\p_W\in\Ass M_q(G)$ if and only if $h_H(q)>0$.
If $h_H(p_0)>0$ then $\lambda_W(q)\ge\binom{q-p_0+r}{r}$ for $q\ge p_0$.
\end{corollary}
\begin{proof}
Apply Theorem~\ref{persist} on $H$ to obtain $h_H(p)\ge1$ for every $p\ge p_0$. Sum the coefficients in Theorem~\ref{length}.
\end{proof}

\section{All fine summands and their homological invariants}
The explicit decomposition in \cite[Theorem 5.2(b)]{inter} concerns one family. In the symbolic--ordinary case the generator set used below is precisely the set indexed by the antichain of \cite[Proposition 2.8]{RY}. The criterion below is a general observation on fine monomial subquotients. Its role here is to separate the cycle components from the remainder. Write $J^+,J^-$ for numerator and denominator at a fixed exponent, and let $\mathcal G$ denote the minimal monomial generators of $J^+$ outside $J^-$. Form a graph $\Gamma$ on $\mathcal G$ by joining distinct $u,v$ if $\operatorname{lcm}(u,v)\notin J^-$. For a component $B$ put $U_B=(u:u\in B)$ and $N_B=(U_B+J^-)/J^-$.

\begin{theorem}\label{components}
All finely graded direct summands of $M_q$ are obtained by taking sums of the $N_B$ over subsets of the components of $\Gamma$. The endomorphism algebra in multidegree zero is a product of one copy of $\K$ for each component. The generator graph for the remainder is obtained by deleting the isolated vertices $x_A$, $A\in\mathcal A_q$.
\end{theorem}
\begin{proof}
Every surviving monomial is divisible by a member of $\mathcal G$. All such divisors are mutually adjacent because their least common multiples divide that monomial. Thus their component is unique and multiplication preserves it whenever the product survives. A degree-zero endomorphism acts by a scalar in each one-dimensional nonzero multidegree. The scalar agrees with that on every generator dividing the monomial and hence is constant on each component. Conversely componentwise scalars give endomorphisms. Idempotents give precisely the indicated projections. The divisor argument in Theorem~\ref{split} shows that each exact witness is a minimal generator whose surviving multiples have no other minimal generator as divisor.
\end{proof}

This argument works for arbitrary monomial subquotients. It classifies actual fine summands, without asserting uniqueness of decompositions after forgetting the grading. Even at levels above first occurrence the remainder may have many components. For example, on a triangle at $q=3$, $D_3$ has three generators of degree five with exponent permutations of $(2,2,1)$ (see \cite[Corollary 4.3]{RY} for this generator list). Their pairwise least common multiples are in $O_3$, so they give three separate components. The pair inequalities force every surviving triple to have sum five and each coordinate at most two.

For a monomial ideal $J$ and $a\in\mathbb N^V$ set
\[
 \Delta_a(J)=\{F\subseteq\operatorname{supp}a:x^{a-\mathbf1_F}\in J\}.
\]
Allow the void complex and take augmented relative homology, with the empty face in degree $-1$. Put
\[
 b_i(B,a)=\dim_\K\widetilde H_{i-1}
 (\Delta_a(U_B),\Delta_a(U_B\cap J^-);\K).
\]
\begin{theorem}\label{betti}
For $n=|V|$ all fine Betti numbers are given by
\[
 \beta_{i,a}(M_q)=\sum_B b_i(B,a)\quad (0\le a_v\le q),
\]
and vanish outside this box. Restriction to the remaining components gives the formula for $\mathcal R_q$. For $M_q\ne0$, put $d=\max_{A\in\mathcal B_q}\alpha(L_A)$, where $L_A=G-N[A]$ and $\alpha$ is independence number. Then
\[
 \operatorname{depth} M_q=n-\max\{i:b_i(B,a)>0\text{ for some }B,a\}.
\]
The module is Cohen--Macaulay exactly when every $b_i(B,a)$ with $i>n-d$ vanishes.
\end{theorem}
\begin{proof}
We detail the relative version of the upper Koszul construction in \cite{MS}. For monomial ideals $V\subseteq U$, tensor the short exact sequence $0\to V\to U\to U/V\to0$ with the Koszul complex on the variables. Each term is free, so the resulting sequence of complexes is exact and gives the long exact homology sequence. In degree $a$ the basis element $x^{a-\mathbf1_F}e_F$ for $U$ exists precisely when the exponent is nonnegative and the monomial lies in $U$. It maps to the oriented face $F$, including the empty face in augmented degree $-1$. The signed Koszul differential deletes one vertex and restores its variable, hence equals the augmented boundary. The inclusion for $V$ is the face inclusion. Taking the quotient therefore gives relative chains shifted by one, whose homology computes $\operatorname{Tor}_i^S(U/V,\K)_a$. Apply this with $U=U_B$ and $V=U_B\cap J^-$. If $a_v>q$, the tests with and without $v$ in a face agree whenever the other vertices are fixed. Indeed membership in either original ideal is unchanged by truncating exponents at $q$, so each minimal generator has exponents at most $q$, also for $U_B$. Coning at $v$ contracts the relative chains. Now apply Theorem~\ref{components} and Auslander--Buchsbaum. The radical formula in Theorem~\ref{split} gives dimension $d$, and depth cannot exceed dimension.
\end{proof}
The criterion is finite and depends on the field through relative homology. It need not be efficient. The first-exponent criterion of Corollary~\ref{first} instead uses the exterior graphs alone.
\begin{example}[The exterior criterion has a boundary]
Take a triangle on $a,b,c$ and attach the path $a,d,e$ of length two. For $M=D,E$ the dimension is one for every $q\ge2$, by the unique triangle with exterior $\{e\}$. At $q=2$ the module is a shifted polynomial ring in $e$. At $q=3$ the class of $a^2bcd$ (writing vertices for variables) is in the socle. Indeed the minimal covers are $\{a,b,d\}$, $\{a,c,d\}$, $\{a,b,e\}$, $\{a,c,e\}$ and $\{b,c,d\}$, each of weight at least three, while the total degree is five. On multiplication by $a,b,c,d,e$ respectively, the resulting monomials factor as
\[
 (ad)(ab)(ac),\quad (ad)(ab)(bc),\quad (ad)(ac)(bc),\quad
 (ad)^2(bc),\quad(de)(ab)(ac).
\]
Theorem~\ref{persist} now forces depth zero at every $q\ge3$. The exterior ring remains Cohen--Macaulay throughout.
\end{example}
\section{Asymptotic local lengths}
We distinguish a general counting principle from the graph-specific leading term. Rasheed and Yao \cite[Section 7]{RY} study polynomiality in blow-up sizes at a fixed symbolic degree and the quasi-polynomial behavior of the number of minimal defect generators in the exponent (proved there for complete multipartite graphs, with a conditional transfer more generally). Here the graph is fixed and the counting function is a length of local torsion, with a volume term that describes the leading asymptotics. General constructibility results for asymptotic invariants are developed in \cite{DMMOW}. The region below is the bounded saturation difference in the volume description of epsilon multiplicity for monomial ideals \cite{JM}.

For a graph $H$ on $n$ vertices with at least one edge, let $P=\operatorname{NP}(I(H))$ and let $y^{[v]}$ denote $y$ with coordinate $v$ reset to one. Define
\[
 \Omega_H=\{y\in[0,1)^n:y\notin P,\quad y^{[v]}\in P\text{ for every }v\},
 \qquad V_H=\operatorname{vol}_n(\Omega_H).
\]
\begin{theorem}\label{asymptotic}
For each family the sequences $h_H(q)$ and $\lambda_W(q)$ are eventually quasipolynomial. For $C$ they are eventually polynomial. Fix an independent $W$. If $H=G-N[W]$ has no edges or has a bipartite connected component, all three local lengths vanish identically for this $W$. Otherwise, writing $r=|N(W)|$ and $n=|V(H)|$, one has $V_H>0$ and
\[
 \lambda_W(q)=\frac{n!}{(n+r)!}V_H q^{n+r}+O(q^{n+r-1})
 \quad(M=D,E),\qquad
 \lambda_W(q)=O(q^{n+r-1})\quad(M=C).
\]
\end{theorem}
\begin{proof}
The tests in Corollary~\ref{count} are Presburger conditions. For ordinary membership quantify integral edge multiplicities with sum $q$ subject to capacity inequalities. Integral closure uses the finitely many rational inequalities of the Newton polyhedron, and the symbolic test uses the finite list of covers. The counting theorem of Woods \cite{Woods} applies to these finite fibres and also to the slices in Theorem~\ref{length}.

For $C$, the graded sum $\bigoplus_{q\ge0} B_q t^q$ (with $B_0=S$) is finite over the Rees algebra of $I$ by normalization \cite{HS}. Its quotient by the Rees algebra is therefore finite. The submodule of elements killed by powers of $\m_H$ is finite as well, hence killed by one fixed power. Over the resulting Artinian degree-zero base the Rees algebra is standard graded (generated by $x_e t$ in degree one), so the Hilbert polynomial theorem gives eventual polynomiality of $h_H$. Convolution with $(1-z)^{-r}$ preserves this property.

If a bipartite component occurs, choose a minimum weighted cover there for the given exponent vector, omitting at least one vertex by inclusion minimality. Increasing that coordinate cannot increase the cover optimum. By the integral bipartite matching theorem with capacities neither matching optimum changes. Orders add across components, so no surviving monomial can be torsion. With no edges there is no discrepancy.

For $D,E$, torsion in $S/J^-$ already belongs to the discrepancy module. Indeed for each minimal cover choose a vertex outside it. Increasing its exponent until denominator membership holds shows the original cover weight was at least $q$. For $E$ Corollary~\ref{count} now counts precisely the lattice points in $q\Omega_H$. Its polyhedral boundary gives
$h_H(q)=V_Hq^n+O(q^{n-1})$ by the unit cube estimate.

For $D$ the change from fractional to integral membership affects only $O(q^{n-1})$ tests in the box. To see this, put $m=|E(H)|$. Rounding down a fractional matching loses at most $m$ units. For an unmodified vector a disagreement requires fractional optimum in $[q,q+m)$. By linear programming duality this optimum is the minimum of the costs of finitely many extreme fractional covers, all nonzero. Each such slab has $O(q^{n-1})$ lattice points. For the tests with coordinate $v$ reset, give $v$ unlimited capacity instead, which is equivalent at threshold $q$. The dual now has the constraint $w_v=0$, and every extreme cover has some nonzero coefficient outside $v$. The same slab estimate holds with the original $v$ coordinate free. Taking a finite union proves the estimate for $D$. For $C$ a nonzero class already requires disagreement in the unmodified test. More explicitly, across the original and $n$ modified duals let $N$ count extreme covers with repetitions and let $\delta$ be the smallest positive entry among them. For each cover fix all but one coordinate with positive coefficient. The remaining interval contains at most $1+\lceil m/\delta\rceil$ integers. Thus the union contains at most $N(1+\lceil m/\delta\rceil)(q+1)^{n-1}$ points, including the free reset coordinate among the fixed choices. For an edgeless graph there is no disagreement.

Finally take a convex combination of all edge incidence vectors using strictly positive coefficients, obtaining $y$. Every coordinate lies strictly between zero and one since each component is nonbipartite. The fractional matching optimum is one. Every optimal fractional cover must satisfy $w_u+w_v=1$ on every edge by equality in the weighted sum. Odd cycles and connectivity force $w\equiv1/2$. Thus resetting any one coordinate to one strictly increases the optimum, since equality would require an old optimum vanishing at that coordinate. Scaling $y$ slightly down gives strict inequalities throughout the definition of $\Omega_H$, hence positive volume. The coefficient after convolution follows from $r$ successive partial sums, including the case $r=0$.
\end{proof}

In particular the eventual associated primes of $D$ and $E$ agree. They are exactly the $\p_W$ with $W$ independent and nonempty residual graph all of whose components are nonbipartite. This is consistent with the eventual associated-prime description for powers in \cite{MMV}. The upper bound for $C$ does not assert a nonzero leading coefficient. For instance, the triangle has $C_q=0$ for all $q$.
\section{Depth and a uniform Cohen--Macaulay criterion}\label{uniform}
Write $G=H\sqcup B$ where $B$ is the union of the bipartite components, including isolated vertices, and $H$ is the union of the remaining components. Put $R=\K[x_v:v\in B]$, $J=I(B)$ and $J^0=R$. Unless otherwise specified, Cohen--Macaulay assertions concern nonzero modules. A witness dominates $H$ if its closed neighbourhood contains $V(H)$.

\begin{theorem}\label{depth}
Suppose $s$ is the first nonzero exponent for the chosen family. If every witness of level at most $q$ dominates $H$, then for $q\ge s$
\[
 \dim M_q=\alpha(B),\qquad
 \operatorname{depth}_S M_q=
 \min_{0\le i\le q-s}\operatorname{depth}_R(R/J^{i+1}).
\]
In particular this applies to $C$ with pairs as witnesses. For either $D$ or $E$ on a nonbipartite graph the following are equivalent:
\begin{enumerate}
\item Every nonzero member of the family is Cohen--Macaulay.
\item Every induced odd cycle dominates $H$, and $B$ consists of a matching and isolated vertices.
\end{enumerate}
\end{theorem}
\begin{proof}
Under the domination hypothesis Theorem~\ref{split} gives dimension $\alpha(B)$ and shows that the ideal of the $H$-variables acts nilpotently. Hence $M_q$ is finite over $R$, and local cohomology with respect to the full maximal ideal agrees with that for the $B$-variables (localizations involving an $H$-variable are zero).

Decompose over $R$ by the exponent $a$ on $H$. For each of the numerator and denominator let its order be the largest level for which $x^a$ belongs to that ideal on $H$, including level zero. Denote these integers by $u$ and $v$, respectively. For fractional matching this means taking the floor. On a bipartite component all three orders coincide by capacitated K\H{o}nig duality, so adding the $B$-order commutes with that floor. The slice is
\[
 J^{\max(0,q-u)}/J^{\max(0,q-v)} .
\]
Every nonzero slice has $u>v$, so its $H$-monomial survives in $M_{v+1}(H)$ and therefore in $M_{v+1}(G)$ by extending by zeros. Hence $v+1\ge s$. Filtering by the intermediate powers bounds the depth below by the minimum depth of $J^i/J^{i+1}$ for $0\le i\le q-s$, ignoring zero layers.

Conversely take a first witness and pad a fixed edge to level $p$ for $s\le p\le q$. For a single cycle the cover order is exactly $p$: a minimum cover using just one endpoint of the selected edge exists. The integer and floored fractional orders are $p-1$ by total mass and the cycle matching. For a pair the fractional order is $p$ and the integral one $p-1$ by parity and componentwise matchings. Thus every indicated nonzero layer occurs as a slice, with $i=q-p$. More explicitly, the padded monomial has orders $(p,p-1)$, and its slice is $J^{q-p}/J^{q-p+1}$. Only finitely many slices are nonzero by nilpotence of the $H$-variables. Depth of their direct sum is their minimum depth by additivity of local cohomology. If $J=0$, only the layer $i=0$ contributes. To compare the two minima put $A_i=R/J^i$ and $F_i=J^i/J^{i+1}$. The exact sequences $0\to F_i\to A_{i+1}\to A_i\to0$ and the depth lemma give
\[
 \operatorname{depth} A_{i+1}\ge\min\{\operatorname{depth} F_i,\operatorname{depth} A_i\},
 \quad
 \operatorname{depth} F_i\ge\min\{\operatorname{depth} A_{i+1},1+\operatorname{depth} A_i\}.
\]
Since $A_0=0$, induction in the first inequality and taking minima in the second give equality of the two running minima. Here and below depth of zero is infinity.

For necessity in the last assertion, choose a maximum independent set $W$ of $B$. Its residual graph is $H$. By Theorem~\ref{asymptotic}, $\p_W$ is associated for all large $q$ in both families. If some induced odd cycle misses a vertex of $H$ in its closed neighbourhood, that vertex can be added to $W$ outside the cycle neighbourhood. Theorem~\ref{split} gives dimension at least $|W|+1$ for large $q$, contradicting unmixedness. Thus all cycles dominate $H$.

It remains to test $B$. Let $b$ count its nontrivial connected components, $l$ its isolated vertices and $m$ its edges. When $m>0$, give each nonisolated vertex weight equal to its degree. On the graph without isolates every cover has weight at least $m$, with equality exactly when it contains one endpoint of each edge. Such covers choose one bipartition side per component. Since $J^{m+1}$ is symbolic as well, the degree complex of the quotient on the nonisolated vertices at these weights is the join of $b$ pairs of disjoint simplices, one pair per component. Indeed a face must avoid a cover of weight at most $m$. Its reduced cohomology in degree $b-1$ is nonzero. Each chosen coordinate satisfies $0\le\deg(v)\le m<m+1$, within the range for the degree-complex calculation (each nonisolated vertex occurs to power $m+1$ in a minimal generator). The degree-complex formula \cite{HM} and adjoining the $l$ free variables give depth at most $b+l$ for $R/J^{m+1}$. A component with more than two vertices forces $\alpha(B)>b+l$. The depth formula now excludes Cohen--Macaulayness for all $q\ge s+m$. Conversely disjoint edge monomials form a regular sequence and the successive layers of a complete intersection are free over $R/J$ by the associated graded description. This also covers $J=0$ directly.
\end{proof}

\begin{corollary}
For $D$ and $E$ on a nonbipartite graph the uniform criterion is equivalent to Cohen--Macaulayness for infinitely many nonzero levels. For $C$, assuming that at least one admissible pair exists and every such pair dominates $H$, the same matching criterion on $B$ is necessary and sufficient.
\end{corollary}
\begin{proof}
Every obstruction in the proof persists at all sufficiently large levels.
\end{proof}

\paragraph{Consequence of Wang and Lu.}
Under the finite-level domination hypothesis in Theorem~\ref{depth}, the monotonicity result of Wang and Lu \cite[Corollary 1.2]{WL} gives the sharper presentation
\[
 \operatorname{depth}_S M_q=\operatorname{depth}_R R/J^{q-s+1}.
\]
Indeed the minimum is attained at its last index. If domination holds at every level and $B$ has an edge, the first level from which depth is constant among nonzero modules is $s-1+\operatorname{dstab}J$. If $J=0$ depth is constant from $s$. The proof of Theorem~\ref{depth} does not require monotonicity.

\begin{example}
If $H$ is a chordless odd cycle and $B$ is a matching with $b$ edges and $l$ isolates, the depth of $D_q,E_q$ is $b+l$ from their first nonzero level onward. If $B$ is a star on $d+1$ vertices ($d\ge2$), this depth is one at every nonzero level. Indeed the first quotient has depth one, attaining the minimum at $i=0$, by the disconnected independence complex. Every higher quotient has positive depth because the ordinary powers are intersections of powers of the two minimal cover primes and neither is maximal.
\end{example}

\section{Graph tests for the remainder and for a single edge}
\paragraph{Minimal generators and parallelizations (background).}
The symbolic and ordinary membership tests on parallelizations are the part-degree tests in \cite[Lemmas 2.1--2.3]{RY}; see also \cite{CDGR}. Deleting zero-capacity vertices first allows the use of the same tests when some classes are empty.

For a vector $a$ replace $v$ by $a_v$ independent copies, with complete adjacency between copy classes of adjacent vertices. Call the resulting graph $G^a$. Its cover number, matching number and fractional matching number are exactly the three weighted tests. Indeed, the symbolic and ordinary tests follow from the part-degree descriptions in \cite[Lemmas 2.2 and 2.3]{RY} by taking the product of all copy variables. For the fractional test, projection sums the masses between classes; conversely an edge mass between two positive classes of sizes $a_i,a_j$ is distributed evenly over their $a_i a_j$ edges, so the load of each copy is at most one. Denote numerator and denominator orders on this graph by $u(a),v(a)$ as in Section~\ref{uniform}.

At a fixed level $q\ge1$, let $\mathcal G_q^M$ be the vectors of minimal generators of $M_q$. For $M=D$ this is exactly the symbolic defect antichain of \cite[Definition 2.4, Proposition 2.8, Lemma 2.10 and Algorithm 1]{RY}. In our order notation its membership criterion is
\[
 0\le a_i\le q,\quad
 u(a)=q,\quad v(a)<q,\quad u(a-\mathbf1_i)=q-1\quad(a_i>0).
\]
For $E$ and $C$ the same elementary order test applies to the corresponding numerator and denominator. To see the equivalence, a surviving monomial is minimal precisely when every immediate proper divisor fails the numerator test: none of its divisors can belong to the denominator. Each order is nondecreasing and decreases by at most one upon removing a copy, including for the floored fractional order. The box bound follows from truncation at $q$. Thus the displayed test for $D$ is a restatement of the cited antichain algorithm, and the analogous tests for $E,C$ are used as input.

Theorem~\ref{components} then determines which of these generators belong to the same fine summand: join labelled vectors when the denominator order on their coordinatewise maximum is below $q$. For $\mathcal R_q$ delete the isolated exact witnesses.

\begin{theorem}[Generators modulo the images from the preceding level]\label{graph}
Let $P_{q+1}$ be the sum of the images of the separate edge maps from $M_q$ to $\mathcal R_{q+1}$. At level $q+1$ form $\mathcal G_{q+1}^M$ and remove the exact witnesses. A remaining generator $a$ survives minimally in $\mathcal R_{q+1}/P_{q+1}$ if and only if for every edge $e$ inside its support,
\[
 u(a-\mathbf1_e)<q.
\]
For $C$, the minimal generators of $\mathcal R_{q+1}/P_{q+1}$ are exactly the squarefree products on $2(q+1)$ vertices inducing an even number of pairwise separated chordless odd cycles, at least four. In particular $P_{q+1}=\mathcal R_{q+1}$ if $2(q+1)>|V(G)|$ or $q+1<6$.
\end{theorem}
\begin{proof}
Theorem~\ref{persist} places all the edge images in the next remainder. A surviving monomial of degree $a$ in this remainder belongs to an individual edge image precisely when $e$ is in its support and $a-\mathbf1_e$ represents a nonzero class at level $q$. The denominator test at level $q$ must fail for this divisor: otherwise multiplication by the edge gives a denominator member at level $q+1$. Hence the numerator test at level $q$ alone decides whether the class occurs in that image. Because fine homogeneous pieces are at most one-dimensional, a sum of these images adds no other nonzero degrees. The quotient is monomial, and its minimal generators are precisely the minimal generators of the remainder that were not killed. This proves the first assertion.

For $C$ put $p=q+1$. Use the extreme matching argument of Section~2 (compare the generator description in \cite{MV}). Its integral edge copies and half-weighted disjoint cycles can be reduced to mass exactly $p$: if the mass is not an integer, replace one cycle by a maximum matching, then remove whole edges as needed, first rounding down further cycles in pairs if necessary. More precisely, whenever the excess is a positive integer and no integral edge remains, rounding two cycles loses exactly one. Minimality forces the resulting loads to equal the generator. The remaining cycles occur in even number, since each has nonintegral half-integer mass and the total is integral. A joining edge between two cycles replaces both by a perfect matching on their union, so we may arrange that the remaining cycles are separated. Any edge factor leaves a member of $B_{p-1}$ upon division, by half-weighting the remaining cycles. A chord also produces an edge factor: retain the odd subcycle cut out by the chord and match the remaining positive even number of vertices along the complementary path. The same division test applies. With no edge factors the case of two cycles is precisely an exact witness, already removed in $\mathcal R_p$.

Conversely, the specified squarefree product belongs to $B_p$ by half-weights and is minimal by degree. It is outside $O_p$ by parity. It belongs to the remainder because the nonisolated support has at least four components. Removing any edge deletes two adjacent vertices of a chordless cycle. The remaining odd path has fractional matching number at most half its order rounded down. Even half-weighting all other cycles leaves total mass at most $p-3/2$, below $p-1$. This proves the assertion.
\end{proof}

\begin{theorem}\label{oneedge}
Fix $e=xy$. Multiplication $M_q\to M_{q+1}$ by $x_e$ fails to be injective exactly when some parallelization with $0\le a_i\le q+1$ satisfies
\[
 u(a)\ge q,\qquad v(a)=q-1,\qquad v(a+\mathbf1_e)=q+1.
\]
For $D,C$ the last two conditions require two independent gains: an optimal old matching leaves exposed two distinct copies adjacent respectively to the new $x$ and $y$. A sufficient condition for injectivity at every level in every family is that $N(x)$ and $N(y)$ have no common vertex and $N(x)\setminus\{y\}$ is completely joined to $N(y)\setminus\{x\}$.
\end{theorem}
\begin{proof}
A nonzero kernel contains a monomial. Cap its coordinates at $q+1$ to preserve both membership tests. Each added copy carries at most one unit, so deleting both copies from an optimum loses at most two, also after taking floors. Since the old denominator order is at most $q-1$ and the new one at least $q+1$, both bounds must be equalities. In the integral case a gain of two uses both new copies separately, and deleting their two edges leaves an old optimum. Conversely the two exposed copies give that gain.

Under the neighbourhood hypothesis, take an optimal fractional or integral matching after adding the two copies. Let $t$ be the mass joining the new copies directly, and $b,c\le1-t$ the masses from them to old copies. Pair up $\min(b,c)$ of these last two masses and reroute them between their old endpoints. These endpoints are distinct and adjacent by hypothesis. Removing the new copies therefore loses at most $t+\max(b,c)\le1$, also in the integral case. This also applies when an old endpoint is a copy of $x$ or $y$, since $xy$ is an edge. The floored optimum cannot gain two.
\end{proof}

The neighbourhood hypothesis is not automatic. Take a triangle disjoint from a path on four vertices. At level two multiply the triangle product by both end variables of the path. The result survives in $D_2,E_2$ but multiplying by the middle edge creates a matching of size three. For $C_3$ use two disjoint triangles and the same path: the end variables add no matching, whereas the middle edge again supplies two additional matched edges.

\section{The normalization discrepancy: exact polynomial data}
Let $M=C$ on $H$ and let $m$ be the number of edges. The next formula is algorithmic. It determines both the degree and the leading coefficient without interpolating a sequence of lengths. Put $\mathsf{D}$ equal to the unsigned vertex-edge incidence matrix. Use the following set of exponent-level pairs
\[
 T=\{(a,p): p\ge1,\ x^a\text{ represents a nonzero class in }
 H^0_{\m_H}(C_p(H))\}.
\]
Membership is the finite test of Corollary~\ref{count}. Write $g+b=(a+\mathsf{D}b,p+|b|)$ for $g=(a,p)$ and $b\in\mathbb N^m$.

\begin{theorem}\label{cells}
Take the list $g_1,\ldots,g_s$ of members of $T$ from which no edge can be subtracted while staying in $T$. This list is finite. For each $j$, keep $b\in\mathbb N^m$ if $g_j+b\in T$ and $(j,b)$ is its lexicographically first representation. The discarded vectors form an upward closed set with finite minimal antichain $D_j$.

Set $l_i=\max_{d\in D_j}d_i$ for each coordinate, taking zero for an empty set. Partition the kept vectors by $c_i=\min(b_i,l_i)$. For each nonempty cell $L$ record $f_L=\#\{i:c_i=l_i\}$ and $t_L=p_j+|c|$, where $p_j$ is the level of $g_j$. For the local length with residual $H$ and neighbourhood size $r$ one has
\[
 \sum_{q\ge1}\lambda_W^C(q)z^q=\sum_L\frac{z^{t_L}}{(1-z)^{f_L+r}}.
\]
If $T$ is empty all coefficients vanish. Otherwise let $f=\max_L f_L$ and $b_*=\#\{L:f_L=f\}$. The eventual polynomial has
\[
 \boxed{\deg=f+r-1,\qquad \text{leading coefficient}=\frac{b_*}{(f+r-1)!}.}
\]
\end{theorem}
\begin{proof}
In the proof of Theorem~\ref{asymptotic} the torsion module is finite over the Rees algebra and killed by a fixed power of the variable ideal. It is therefore finite over the polynomial ring acting by the edge operators alone. Splitting a finite generating set into fine homogeneous components gives monomial generators since the components have dimension at most one. If a fine generator contributes to a given nonzero degree by a positive-degree product of edge operators, removing the last operator leaves a nonzero class. This preceding class still lies in the torsion submodule, since the product starts there. Consequently any degree admitting no such subtraction must already occur among the chosen finite generators. Hence the irreducible list is finite. Every member is reached by repeated edge additions by reversing a descent in level.

Here the edge operators have degrees $(\mathbf1_e,1)$ and act by multiplication by $x_e t$. For clarity, if $g_j+b$ belongs to $T$, the corresponding product is nonzero: it has precisely that monomial representative, and entering the ordinary denominator at any intermediate step would force the final monomial into the denominator. Thus representations can be compared as exponent-level pairs. For each fixed pair there are only finitely many representations since $|b|$ is prescribed once $j$ is fixed.

If an edge product vanishes it stays zero under further multiplication. If an earlier representation exists, translating both by the same nonnegative vector preserves the order whenever the resulting class survives. Indeed, adding $c$ fixes both generator indices and preserves the first unequal edge coordinate if the indices agree. Both products still have the same exponent and level, so if one survives then both do. Thus the discarded set is upward closed and Dickson's lemma gives finiteness. A box cell is entirely kept or entirely discarded since domination of any $d\in D_j$ is determined by $c$. Each kept cell contributes the geometric factors for its free coordinates, and unique representatives prevent double counting. Apply Theorem~\ref{length}. Nonempty $T$ gives infinitely many nonzero levels by Theorem~\ref{persist} applied to the maximal associated prime on $H$, hence $f\ge1$. Expanding the largest poles gives the claimed positive coefficient.

All lists are effective. In fact, $T$, edge subtraction, earlier representations and minimal discarded vectors are Presburger tests. Enumerate each finite list by requesting a further solution excluding those already found, stopping when the existential sentence is false. In particular the exact coefficient at $q$ is the sum over cells of $[z^{q-t_L}](1-z)^{-f_L-r}$, taking negative indices as zero. For $q>\max_L t_L$, terms with $f_L+r=0$ disappear and the others are ordinary binomial polynomials. The choice of order can change the cells but not the two polynomial invariants.
\end{proof}

\begin{example}[Sharpness on two odd cycles]\label{cycles}
Suppose $H$ is the disjoint union of two chordless odd cycles of lengths $2a+1,2b+1$. Set $n=2(a+b+1)$ and $p_0=n/2$. Then
\[
 \sum_{q\ge1}\lambda_W^C(q)z^q=\frac{z^{p_0}}{(1-z)^{n+r}}.
\]
Indeed take an extreme optimal fractional matching with integral vertex capacities. Subtract integer parts of edge weights. Among the remaining edges a path component cannot occur: each endpoint with just one nonintegral edge is slack by integrality, allowing an alternating perturbation. The only possible remaining components are full odd cycles, tight at every vertex by extremality, hence with fractional parts one half. Rounding on one such cycle loses only one half. An integral threshold gap therefore requires both cycles fractional and the optimum equal to the threshold. All capacities are then saturated. Conversely each vector $\mathbf1+\mathsf{D}b$ with $b\ge0$ integral gives a gap at $p_0+|b|$ by odd component totals. It is killed by every variable: at base weights doubling any vertex allows both incident edges and a matching on the remaining path in that cycle, together with a maximum matching in the other. Add back $b$. The unsigned incidence matrix $\mathsf{D}$ is invertible over the rationals by alternating around each odd cycle, so the representations are unique. Thus for $q\ge p_0$ the local length is $\binom{q-p_0+n+r-1}{n+r-1}$. This proves the formula and attains the order bound of Theorem~\ref{asymptotic}.
\end{example}

\begin{example}[Overlapping edge representations]\label{collision}
For $H=K_4\sqcup K_3$ the local series is $4z^3/(1-z)^{7+r}$. Here different products of edges may have identical degrees, since the three perfect matchings on four vertices have the same incidence vector.

The ordinary threshold test on a clique is also given in \cite[Lemma 4.1]{RY}. In terms of the total capacity $N$ and largest capacity $m$, the integral optimum is $\min(\lfloor N/2\rfloor,N-m)$ and the fractional optimum is $\min(N/2,N-m)$. For the first equality, if one class dominates, pair every other copy to it. Otherwise repeatedly pair two largest classes: after one step each class is at most $\lceil(N-2)/2\rceil$ when initially $m\le N/2$ (in the odd case the original maximum was at most $(N-1)/2$). Proceed by induction. Doubling capacities proves fractional attainability, and the two upper bounds are immediate.

A threshold gap therefore requires both clique totals to be odd, say $2i+1,2j+1$, with largest entries at most $i,j$ respectively, and $p=i+j+1$. Increasing any coordinate by one allows an additional integral edge, so every class is in the socle. On four vertices the count by inclusion-exclusion is
$\binom{2i+4}{3}-4\binom{i+3}{3}=4\binom{i+2}{3}$,
and on three vertices it is $\binom{j+1}{2}$ since $b_i=j-a_i\ge0$ satisfy $\sum b_i=j-1$. For $j=0$ there are no solutions, and for $j\ge1$ the upper bounds $b_i\le j$ are automatic. Multiplying the two series with an extra factor $z$ gives $4z^3/(1-z)^7$ before the neighbourhood factor. In particular the cell invariants in Theorem~\ref{cells} are $f=7$ and $b_*=4$.
\end{example}

\section{Stabilization and tests uniform in the exponent}
For a residual graph $H$ set $s_M(H)=\min\{p:h_H(p)>0\}$, with minimum infinity for the empty set. By Corollary~\ref{count} this is the least positive $p$ admitting an integer capacity vector in the finite torsion test. In particular Theorem~\ref{cells} gives $s_C(H)=\min_j p_j$ with the same empty-set convention.

\begin{theorem}\label{stable}
The least positive level of permanent stabilization of $\Ass M_q(G)$ is
\[
 \max\big(\{1\}\cup\{s_M(G-N[W]):W\in\Ind(G),\ s_M(G-N[W])<\infty\}\big).
\]
All thresholds are decidable. Only independent $W$ are used in the maximum. For $D,E$ on a nonempty residual graph $H$ whose $k$ components are nonbipartite, choose spanning odd closed walks of lengths $l_1,\ldots,l_k$, counting repeated occurrences. Then
\[
 s_D(H)\le 1+\sum_i(l_i-1)/2,\qquad
 s_E(H)\le (1+\sum_i l_i+\delta)/2,
\]
where $\delta=0$ for odd $k$ and $\delta$ is the shortest odd cycle length in $H$ for even $k$.
\end{theorem}
\begin{proof}
Corollary~\ref{threshold} identifies the first occurrence at each prime. Persistence gives the maximum, and Presburger decidability determines whether a threshold exists. For $D$, use the chosen walks (such walks exist by inserting out-and-back tree excursions into an odd cycle in each component). Give each vertex its number of occurrences, omitting the repeated terminal point. We count occurrences at distinct positions as distinct copies, including at repeated vertices. Pair consecutive positions leaving one unmatched per walk. Component totals show optimality and covers use at least $(l_i+1)/2$ positions. For a walk of length $2t+1$, use the extra copy and the chosen occurrence to match both neighbouring positions, then match the remaining $2t-2$ consecutive positions in pairs. The two neighbours may represent the same vertex but are distinct copies. This increases the matching size by one. This produces a socle class.

For $E$ append a shortest odd cycle as one extra walk if $k$ is even, adding its occurrences to the capacities. Total weight is odd. Half-units around every walk saturate all capacities, even when walks overlap. Cover weights exceed half the total. Adding one copy at any vertex saturates the enlarged capacities fractionally by the preceding integral construction on one walk and half-units on all others. This proves the second bound.
\end{proof}

For $D$ the threshold question is also accessible via the ear-decomposition description of associated primes of ordinary powers in \cite{LT}, after excluding minimal cover primes. We give the walk bounds to obtain explicit finite search ranges for both families.

\paragraph{Ordinary threshold.}
For $H$ with an edge, \cite[Theorem 2.1(2)]{KMV} gives
$s_D(H)=\min\{p\ge1:\operatorname{depth}S_H/I(H)^p=0\}$
because the homogeneous maximal ideal is not a minimal cover prime. For related depth formulas see \cite{WL}.

\begin{corollary}\label{decide}
For each fixed graph and characteristic there is a finite decision procedure for Cohen--Macaulayness of every nonzero member of any of the three families. The set of failing levels is effectively eventually periodic. The same holds for failure of injectivity of a specified edge.
\end{corollary}
\begin{proof}
Use directly the relative Koszul pair of Theorem~\ref{betti} with numerator and denominator, without separating components. There are only finitely many pairs of complexes on the fixed vertex set. For each, compute its augmented relative homology over the prime field of the specified characteristic. Existence of a multidegree realizing the pair is a Presburger formula in $q$: require $0\le a_i\le q$ and prescribe the membership or nonmembership tests on each face, disallowing subtractions with a negative coordinate. Dimension is specified by the finite witness list in Theorem~\ref{split}. Combining these conditions expresses existence of homology above the projective-dimension cutoff, excluding zero levels. For an edge use Theorem~\ref{oneedge}. One-variable Presburger sets are effectively eventually periodic by quantifier elimination \cite{Woods}. Emptiness is decidable as well.
\end{proof}

\section{A filtration by nonisolated support}
For a monomial $x^a$ let $U(a)$ be the vertices of positive degree in the induced graph on $\Supp(a)$. For $U\subseteq V(G)$ set $L_U=G-N[U]$ and let
\[
 P_q(U)=\bigoplus_{\Supp(b)=U} M_q(G[U])_b
\]
be the full-support submodule over $\K[x_U]$. We write $\K[\Ind(L_U)]$ for the quotient by the edge ideal of $L_U$.

\begin{theorem}
Let $F_k$ be the span of nonzero monomial classes with $|U(a)|\ge k$. These submodules filter $M_q$, with $F_0=M_q$ and $F_{|V|+1}=0$. There are finely graded $S$-isomorphisms
\[
 F_k/F_{k+1}\cong
 \bigoplus_{\substack{|U|=k\\G[U]\ {\rm has\ no\ isolated\ vertices}}}
 P_q(U)\otimes_\K\K[\Ind(L_U)],
\]
where the variables of $N(U)\setminus U$ act by zero. In particular the finely graded Hilbert series is the sum of the products of the factor series.
\end{theorem}
\begin{proof}
Enlarging a support cannot destroy an incident edge, so $U(a)$ grows by inclusion under nonzero multiplication. If $U(a)=U$, the rest of the support is an independent set in $L_U$. Conversely any such independent set can be appended to a monomial of full support $U$. Membership of the three ideals is unchanged by these exterior exponents. Indeed, after restricting to the support, the extra vertices are isolated. Restriction works because zero-capacity vertices contribute no matching and can be included in a cover for free.

This gives the required bijection of monomial bases. Multiplication inside $U$ is the action on $P_q(U)$. A neighbour of $U$ enlarges the nonisolated support and hence acts by zero in the factor. In the exterior, adjoining a vertex that creates an edge also enlarges that support, exactly the zero action in the independence ring. All other exterior products are unrestricted. This proves linearity and the series formula follows by additivity.
\end{proof}

\begin{example}[A genuine extension]
Take $G=K_5\sqcup K_2$ with exterior edge $uv$, $q=4$, and $M=D$ or $E$. Let $m$ be the product of the five clique variables. This monomial is one of the known symbolic defect generators on $K_5$ (\cite[Corollary 4.3]{RY}); the point of the example is the obstruction to a finely graded section of the filtration. A minimum cover of the clique has size four, and even $x_ux_vm$ has degree seven, below the denominator threshold eight. Hence $m$ survives in $F_5/F_6$ and its product with $x_ux_v$ vanishes there but survives in $F_5$. There is no other lift of the same multidegree. The projection $F_5\to F_5/F_6$ has no finely graded section.
\end{example}

\subsection{A finite recursion for the Hilbert series}
The Hilbert series here record all surviving monomials, whereas the multigraded series of \cite[Section 3]{RY} records the minimal-generator space $D_q/\m D_q$.
Write $A(H)=\HH(M_q(H);\mathbf x)$ and $B(H)=\HH(P_q(V(H));\mathbf x)$, viewed as series in all variables by extension of exponents by zero. Restriction to a support and Boolean inversion give
\[
 B(H)=\sum_{T\subseteq V(H)}(-1)^{|V(H)|-|T|} A(H[T]).
\]
To compute $A(H)$ for a graph with isolated vertices one can discard them and multiply by the Hilbert series of their polynomial ring. For a graph without isolated vertices the filtration computes all contributions with proper nonisolated support from smaller graphs. The remaining full-support contribution can be evaluated without any regularity formula by the following finite sum:
\[
 B(H)=\sum_{\substack{b\in\{1,\dots,q\}^{V(H)}\\
                 x^b\in J^+_q(H)\setminus J^-_q(H)}}
 \mathbf x^b\prod_{v:b_v=q}(1-x_v)^{-1}.
\]
Indeed truncating each exponent at $q$ preserves ordinary and fractional tests by the incidence bound in Corollary~\ref{count}, and preserves the symbolic test because each cover containing a truncated variable already has weight at least $q$. The displayed terms partition full-support monomials by their truncations.

\section{Further questions}
The description of $\mathcal R_q$ determines its support and its fine summands, but does not express its resolution recursively in terms of $M_{q-1}$. Can one determine the components of the remainder without enumerating parallelizations? Can one read the polynomial degree for $C$ directly from induced subgraphs, avoiding the antichains of Theorem~\ref{cells}? A structural characterization of uniform Cohen--Macaulayness for $C$ beyond the domination hypothesis is also open in this treatment.

\paragraph{Disclosure.} The preparation of this revision involved OpenAI's ChatGPT for mathematical exploration, drafting proofs and editing the text. The author is responsible for the results, proofs, references and final text.

\end{document}